\documentclass[11pt]{article}
\usepackage[margin=1.1in]{geometry}
\usepackage{amsmath,amssymb,amsthm}
\usepackage[hidelinks]{hyperref}
\newtheorem{theorem}{Theorem}
\newtheorem{corollary}[theorem]{Corollary}
\theoremstyle{remark}
\newtheorem{example}{Example}
\newcommand{\R}{\mathbb R}
\newcommand{\T}{\mathsf T}
\newcommand{\norm}[1]{\lVert #1\rVert}
\DeclareMathOperator{\grad}{grad}
\DeclareMathOperator{\Hess}{Hess}
\DeclareMathOperator{\dist}{dist}
\DeclareMathOperator{\diag}{diag}

\title{Sharp Gradient Exponents for Equality-Constrained Generalized Trust-Region Subproblems}
\author{Shuang Wu\textsuperscript{1} \and Yong Xia\textsuperscript{1,2}}
\newcommand{\authoraffiliations}{%
 \begin{center}
 \small
 \textsuperscript{1}School of Mathematical Sciences, Beihang University, Beijing, China\\
 \textsuperscript{2}LMIB of the Ministry of Education, Beihang University, Beijing, China
 \end{center}%
}
\date{}
\hypersetup{pdftitle={Sharp Gradient Exponents for Equality-Constrained Generalized Trust-Region Subproblems},pdfauthor={Shuang Wu and Yong Xia}}

\begin{document}
\maketitle
\authoraffiliations

\begin{abstract}
For equality-constrained generalized trust-region subproblems, we classify the sharp local gradient exponents at global minimizers. At each minimizer on a positive-dimensional smooth part of the feasible set, the objective gap is locally equivalent in analytic coordinates to a squared norm, possibly with flat directions, or to a squared norm plus the square of a nonzero quadratic form. The two forms give optimal Kurdyka--{\L}ojasiewicz exponents \(1/2\) and \(3/4\), respectively, whenever the objective is locally nonconstant. A criterion on the kernel of the Lagrangian Hessian distinguishes the two cases and allows the global solution set to be nonisolated or singular. For a unique global minimizer on a smooth positive-dimensional feasible set, the classification proves Conjecture~1 of Balashov, Polyak, and Tremba. We also establish sharp error bounds to the full solution set and show that a strict local minimizer with singular restricted Hessian is the unique global minimizer.
\end{abstract}



\section{Introduction}

The equality-constrained generalized trust-region subproblem is
\begin{equation}\label{eq:problem}
 \min_{x\in Q} f(x),\qquad
 f(x)=x^\T A_2x+b_2^\T x,\qquad
 Q=\{x\in\R^n:q(x)=x^\T A_1x+b_1^\T x+c=0\},
\end{equation}
where \(A_1,A_2\) are real symmetric matrices. The model includes sphere and ellipsoid constraints as well as noncompact quadrics. Mor\'e \cite{More} developed global optimality conditions for generalized trust-region problems. Pong and Wolkowicz \cite{PW} studied the interval-bounded model and its reduction to an equality-constrained problem. The equality S-lemma of Xia, Wang, and Sheu \cite{XWS} gives a global nonnegativity certificate for a quadratic on a quadric. Related convex reformulations and complexity results are developed by Wang and K{\i}l{\i}n\c{c}-Karzan \cite{WKK}, including results for the equality variant under their regularity assumptions. Wang, Lu, and K{\i}l{\i}n\c{c}-Karzan \cite{WLK} study first-order algorithms and linear convergence under a regularity condition for the inequality-constrained model. Jiang, Li, and Wu \cite{JLW} use a linear congruence canonical form of the two quadratic matrices to obtain second-order cone reformulations, including for the equality variant. Our local analytic coordinates describe the objective gap on the original feasible set near a specified minimizer and determine its sharp gradient exponent.

Suppose \(Q\) is a positive-dimensional \(C^2\) embedded manifold without boundary near a minimizer \(x_*\). With the metric induced by the Euclidean inner product, write
\[
 F(x)=f(x)-f(x_*),\qquad
 G(x)=\norm{\grad_Q f(x)}=\norm{P_{T_xQ}\nabla f(x)} .
\]
The local Kurdyka--{\L}ojasiewicz (KL) gradient inequality with exponent \(\theta\in[0,1)\) is
\begin{equation}\label{eq:kl}
 G(x)\ge C F(x)^\theta
 \qquad(x\in Q,\ \norm{x-x_*}<\varepsilon,\ F(x)>0)
\end{equation}
for some \(C,\varepsilon>0\). The smallest admissible exponent, when attained, gives the strongest local estimate. Balashov, Polyak, and Tremba \cite{BPT} use the Le\.za\'nski--Polyak--{\L}ojasiewicz (LPL) formulation \(G^\alpha\ge \mu F\) for \(\alpha\ge1\). When these exponents are positive and optimal, \(\theta_* = 1/\alpha_*\), where \(\alpha_*\) is the largest admissible LPL exponent. If the restriction is locally constant, the KL inequality has no points with positive gap to test and the LPL exponents have no finite upper endpoint.

Balashov, Polyak, and Tremba \cite[Example 3 and Conjecture 1]{BPT} identified two possible orders on a circle. On \(x^2+y^2=y\), the objective \(y-px^2\), for \(0<p\le1\), restricts to \((1-p)x^2+y^2\) and has a unique global minimum at the origin. Since \(y=x^2+O(x^4)\) on the branch through the origin, the gap has order two when \(p<1\) and order four when \(p=1\). The gradient has order one and three, respectively. They conjectured that the resulting LPL exponents \(2\) and \(4/3\) exhaust the possibilities at unique global minimizers of \eqref{eq:problem}. Balashov \cite{Bal} relates the LPL inequality to growth conditions on compact analytic manifolds in the analysis of gradient projection.

For sphere-related problems, Liu, Wu, and So \cite{LWS} prove a gradient inequality with exponent \(1/2\) for a class of homogeneous quadratic objectives on the Stiefel manifold. Jiang and Li \cite[Theorem 4.8]{JL} establish KL estimates with exponents \(1/2\) and \(3/4\) for the trust-region problem on a closed ball. Their gradient estimates can be transferred to the sphere by subtracting \(\rho\norm{x}^2\) from the objective for sufficiently large \(\rho\). The shifted negative gradient then has positive radial component on the sphere, so its distances to the normal ray of the ball and the normal line of the sphere coincide. Chen, Pan, and Qi \cite{CPQ} classify the smallest KL exponents for quadratic restrictions to affine sections of the sphere at general reference points. This includes the ellipsoid case by an invertible affine change of variables. For general quadrics the constraint quadratic form can be indefinite on the Lagrangian kernel, and the sharp exponent can vary across the global solution set.

We give a classification for arbitrary quadrics at global minimizers, including nonisolated minimizers. At a regular point of the defining equality, the criterion uses the linear and quadratic parts of the translated constraint on the kernel of the Lagrangian Hessian. The proof constructs exact local coordinates that also describe the solution set. The classification proves Conjecture~1 of Balashov, Polyak, and Tremba \cite{BPT} in the smooth positive-dimensional setting and gives sharp local error bounds to the full solution set. Combined with the second-order characterization of Ai, Zhang, and Yuan \cite{AZY}, it also yields the sharp exponents at strict local minimizers.

The remainder of this paper is organized as follows. Section~\ref{sec:forms} establishes the exact local forms and determines the sharp gradient exponents. Section~\ref{sec:global} treats unique global minimizers and gives sharp error bounds to the solution set. Section~\ref{sec:local} treats strict local minimizers. Section~\ref{sec:examples} illustrates the classification, and Section~\ref{sec:conclusion} concludes.

\section{Exact local forms and gradient exponents}\label{sec:forms}

For a regular minimizer \(x_*\), let
\[
 a=\nabla q(x_*),\quad T=a^\perp,\quad
 \nabla f(x_*)+\lambda a=0,\quad H=A_2+\lambda A_1,\quad K=\ker H .
\]
The stationarity multiplier \(\lambda\) is unique. By \(A_1|_K\) we mean the symmetric quadratic form restricted to \(K\). We use this notation only for a quadratic form, without assuming \(K\) is invariant under \(A_1\).

\begin{theorem}[Classification at global minimizers]\label{thm:main}
Let \(x_*\) be a global minimizer of \eqref{eq:problem} and suppose \(Q\) is a positive-dimensional \(C^2\) embedded manifold without boundary near \(x_*\).

If \(A_1=0\) or \(\nabla q(x_*)=0\), the feasible set is an affine subspace and in local coordinates,
\begin{equation}\label{eq:squared}
 F=\norm{v}^2,
\end{equation}
possibly with flat coordinates. Otherwise \(H\succeq0\), and there are real-analytic coordinates on \(Q\), centered at \(x_*\), with the following properties.
\begin{enumerate}
 \item If \(K\not\subseteq T\), the gap has the form \eqref{eq:squared}, possibly with flat coordinates.
 \item If \(K\subseteq T\), the gap has the form
 \begin{equation}\label{eq:quartic}
 F=\norm{v}^2+(w^\T B w)^2,
 \end{equation}
 where \(w\) has dimension \(\dim K\) and \(B\) represents \(A_1|_K\) in a basis of \(K\).
\end{enumerate}
If the objective is locally nonconstant, the smallest KL exponent is attained and is \(3/4\) exactly when \(K\subseteq T\) and \(B\ne0\) in the regular, nonaffine-equation case. In all other cases it is \(1/2\). The corresponding largest LPL exponents are \(4/3\) and \(2\).
\end{theorem}

\subsection{Quadratic representation and the first cases}

Translate \(x_*\) to zero. In the translated variables,
\[
 q(x)=a^\T x+x^\T A_1x,\qquad
 F(x)=b^\T x+x^\T A_2x
\]
with \(b=\nabla f(x_*)\) in the original variables. If \(A_1=0\), the feasible set is a linear subspace. If \(a=0\), the feasible set is a cone. The curve \(s\mapsto sx\) shows that each feasible \(x\) belongs to \(T_0Q\). Conversely, for \(h\in T_0Q\), take a feasible curve \(x(s)=sh+o(|s|)\). Dividing \(q(x(s))=0\) by \(s^2\) and passing to the limit gives \(h^\T A_1h=0\). Thus \(Q=T_0Q\) in this case. On a linear subspace the linear term of the gap vanishes by stationarity, and the quadratic term is positive semidefinite. Diagonal scaling gives \eqref{eq:squared}.

Assume now \(A_1\ne0\) and \(a\ne0\). The multiplier identity gives
\begin{equation}\label{eq:repr}
 F(x)+\lambda q(x)=x^\T Hx,\qquad F(x)=x^\T Hx\quad(x\in Q).
\end{equation}
For each direction \(h\) with \((a^\T h)(h^\T A_1h)\ne0\), the line through zero in direction \(h\) meets \(Q\) again at \(s_hh\) with \(s_h=-a^\T h/(h^\T A_1h)\). Global optimality gives \(s_h^2h^\T Hh\ge0\). Such directions are dense because the product is a nonzero polynomial. Hence \(H\succeq0\). This gives a direct proof of the positive semidefinite certificate at the minimizer, consistent with the general results in \cite{More,XWS}.

Normalize the positive definite block of \(H\) on \(K^\perp\) by a linear change of variables. In ambient coordinates \((z,y)\in\R^{\dim K}\times\R^{\operatorname{rank}H}\), the gap on \(Q\) is \(\norm{y}^2\). If \(K\not\subseteq T\), the differential of \(q\) in some \(z\)-direction is nonzero. The implicit function theorem eliminates that coordinate and leaves \(y\) as free coordinates, giving \eqref{eq:squared}. This includes the locally constant case when \(H=0\) and \(K\not\subseteq T\).

\subsection{A norm-preserving change of coordinates}

Suppose \(K\subseteq T\). There is no linear term in \(z\), and the linear term in \(y\) is nonzero. Rotate \(y\) so its linear term in the constraint is a negative multiple of its last component. Divide the equation by the magnitude of that coefficient to obtain
\begin{equation}\label{eq:b}
 z^\T Bz=\beta(z,y)^\T y,\qquad
 \beta(z,y)=e_m-2C^\T z-Dy,\qquad m=\operatorname{rank}H\ge1,
\end{equation}
where \(e_m\) is the last coordinate vector and \(D=D^\T\). The positive rescaling of the constraint can be absorbed into the basis used to represent \(A_1|_K\).

Write \(\widehat\beta=\beta/\norm{\beta}\). Choose an analytic orthogonal matrix \(R\) with last column \(\widehat\beta\) and \(R(0,0)=I\). To construct the other columns, project the first \(m-1\) coordinate vectors onto the orthogonal complement of the last column and apply Gram--Schmidt. The denominators stay positive near the origin. For \(m=1\) the orthogonal matrix is just \(1\) near zero. Set
\[
 (v,\eta)=R(z,y)^\T y,\qquad
 w=\frac{z}{\sqrt{\norm{\beta(z,y)}}}.
\]
The ambient map \((z,y)\mapsto(w,v,\eta)\) has identity derivative at zero. It preserves the value \(\norm{y}^2=\norm{v}^2+\eta^2\), and \eqref{eq:b} becomes \(\eta=w^\T Bw\). Thus \((w,v)\) are local analytic coordinates on \(Q\) and the gap is exactly \eqref{eq:quartic}.

\subsection{Admissibility and sharpness}

Let \(\psi\) be any of the local charts above, with Jacobian \(J\), and let \(g=F\circ\psi\). Since the columns of \(J\) span the tangent space, the chain rule gives
\[
 G(\psi)^2=\nabla g^\T(J^\T J)^{-1}\nabla g .
\]
Consequently \(G\circ\psi\) is comparable to \(\norm{\nabla g}\) locally. This direct metric argument also explains why the nonorthogonal coordinate changes used here preserve the optimal exponent, in line with the KL calculus in \cite{LP}.

For \(g=\norm{v}^2\) with a nonempty \(v\)-block, \(\norm{\nabla g}=2g^{1/2}\). Along any unit coordinate line in the \(v\)-block, the gradient has order one and the gap order two, which rules out a smaller exponent. The same proof applies if \(B=0\) in \eqref{eq:quartic}.

For \eqref{eq:quartic} with \(B\ne0\), write \(p(w)=w^\T Bw\) and let \(\sigma>0\) be the least absolute nonzero eigenvalue of \(B\). In an eigenbasis,
\[
 |p(w)|\le \sigma^{-1}\norm{Bw}^2,\qquad
 \norm{\nabla g}^2=4\norm{v}^2+16p(w)^2\norm{Bw}^2.
\]
Hence, for \(\norm{v}\le1\), the squared gradient dominates a positive constant times \(\norm{v}^3+|p(w)|^3\), which in turn dominates a positive constant times \(g^{3/2}\). This proves \eqref{eq:kl} at \(3/4\). Along \(v=0,\ w=se\) for a unit eigenvector \(e\) of a nonzero eigenvalue, \(g\) has order four and the gradient norm has order three. Thus \(G/F^\theta\) tends to zero for every \(\theta<3/4\) along this curve. This completes the proof of Theorem~\ref{thm:main}.

\section{Unique minimizers and sharp error bounds}\label{sec:global}

\begin{corollary}[The Balashov--Polyak--Tremba conjecture]\label{cor:conj}
Under the hypotheses of Theorem~\ref{thm:main}, assume the global minimizer \(x_*\) is unique. If \(\Hess_Q f(x_*)\) is positive definite, then \(\theta_*=1/2\) and \(\alpha_*=2\). If it is singular, then \(\theta_*=3/4\) and \(\alpha_*=4/3\). In the latter case the gap has the exact local form \(\norm{v}^2+\norm{w}^4\), with \(\dim w=\dim\ker\Hess_Q f(x_*)\).
\end{corollary}
\begin{proof}
In the affine case uniqueness makes the restricted quadratic form positive definite. In the regular nonaffine-equation case, the nullity of the restricted Hessian is \(\dim(K\cap T)\), since it is represented in any tangent basis \(L\) by \(2L^\T HL\) and \(H\succeq0\). If \(K\not\subseteq T\) and \(K\cap T\ne\{0\}\), the elimination in the proof of Theorem~\ref{thm:main} leaves at least one flat coordinate, contradicting uniqueness. Thus a singular restricted Hessian gives \(K\subseteq T\) and \(K\ne\{0\}\). In \eqref{eq:quartic}, uniqueness requires \(w^\T Bw\ne0\) for each \(w\ne0\), because any nonzero zero can be scaled into the local chart. The form is therefore positive or negative definite, and linear scaling of \(w\) gives the stated form. If the Hessian is positive definite, the quadratic local form has no flat coordinates.
\end{proof}

\begin{corollary}[Sharp error bounds to the solution set]\label{cor:error}
Let \(S=\arg\min_Q f\), and let \(x_*\in S\) satisfy the hypotheses of Theorem~\ref{thm:main}. If the objective is locally nonconstant, the largest exponent \(\gamma\) for which
\[
 \dist(x,S)\le C F(x)^\gamma
\]
holds on a feasible neighborhood of \(x_*\) is attained and equals \(1/4\) in the case of \eqref{eq:quartic} with \(B\ne0\), and \(1/2\) in all other cases, including \eqref{eq:quartic} with \(B=0\).
\end{corollary}
\begin{proof}
After shrinking the neighborhood, the chart and its inverse are Lipschitz and distance to \(S\) is comparable to coordinate distance to the local zero set of the gap. Indeed, points of \(S\) outside the chart neighborhood are bounded away from \(x_*\), while the distance to \(S\) is at most \(\norm{x-x_*}\). For a squared norm with flat coordinates the coordinate distance is exactly \(\norm{v}\), so the claim follows.

For \eqref{eq:quartic} with \(B\ne0\), the zero set is given by \(v=0,\ p(w)=0\). We show \(\dist(w,\{p=0\})\le C_0 |p(w)|^{1/2}\). By an invertible linear change of coordinates, \(p\) becomes \(\norm{w_+}^2-\norm{w_-}^2\), with additional free kernel coordinates. If \(p\) is semidefinite, set the nonzero spectral block to zero. In the indefinite case, shorten the block of larger norm to the smaller norm while leaving its direction and the other coordinates fixed. The displacement in these coordinates is \(\big|\norm{w_+}-\norm{w_-}\big|\), whose square is at most \(|p(w)|\). The constructed point lies in the chart for \(w\) sufficiently small. It follows that the distance to the solution set is bounded by a constant times \(\norm{v}+|p(w)|^{1/2}\), which is \(O(F^{1/4})\).

For sharpness, take \(v=0,\ w=se\) for a nonzero-eigenvalue unit eigenvector \(e\) of \(B\). The zero set of \(p\) is a closed cone, so the coordinate distance to it is \(|s|\dist(e,\{p=0\})\), with a positive coefficient. Since \(F\) has order four on this curve, \(\gamma>1/4\) is impossible.
\end{proof}

\section{Strict local minimizers}\label{sec:local}

For local nonglobal minimizers of the equality-constrained problem, Wang, Song, and Xia \cite[Theorem 3.2]{WSX} establish positive definiteness of the restricted Hessian under a joint definiteness assumption and their regularity hypotheses. Ai, Zhang, and Yuan \cite{AZY} establish this positive definiteness for strict local nonglobal minimizers without joint definiteness. The second-order statement used below is Lemma~2.16 and Theorem~2.18 of their preprint \cite{AZYpre}. Our global classification then gives uniqueness in the singular case and determines the optimal gradient exponent in both cases.

\begin{corollary}[Sharp exponents at strict local minimizers]\label{thm:strict}
Suppose \(x_*\) is a strict local minimizer of \eqref{eq:problem} and \(Q\) is a positive-dimensional \(C^2\) embedded manifold without boundary near \(x_*\). If the restricted Hessian is positive definite, then \(\theta_*=1/2\). If it is singular, then \(x_*\) is the unique global minimizer, and \(\theta_*=3/4\).
\end{corollary}
\begin{proof}
At a positive definite restricted Hessian, Taylor expansion in a local chart gives a gap comparable to the square of the coordinate norm and a gradient norm comparable to the coordinate norm. A line in the chart proves sharpness.

Suppose the restricted Hessian is singular. In the affine-subspace cases of Theorem~\ref{thm:main}, strict local minimality forces the restricted quadratic form to be positive definite. Hence the equality is regular at \(x_*\) and \(A_1\ne0\). By \cite[Theorem 2.18]{AZYpre}, a strict local nonglobal minimizer has a positive definite restricted Hessian. Thus \(x_*\) is global.

Translate \(x_*\) to zero. The identity \eqref{eq:repr} and \(H\succeq0\) give \(S=Q\cap K\). Singularity gives \(K\cap T\ne\{0\}\). If \(K\not\subseteq T\), the feasible chart of Theorem~\ref{thm:main} has at least one flat direction because \(\dim K-1=\dim(K\cap T)\ge1\). This contradicts strict local minimality. Thus \(K\subseteq T\), and any nonzero solution \(z\in K\) of \(z^\T A_1 z=0\) would yield the feasible global minimizers \(sz\) for all real \(s\). Strict local minimality excludes this possibility. Hence \(S=\{0\}\), and Corollary~\ref{cor:conj} gives the sharp exponent \(3/4\).
\end{proof}

\section{Examples}\label{sec:examples}

\begin{example}[Different exponents on the same solution set]
For \(\min t^2\) subject to \(t=z_1^2-z_2^2\), the solution set consists of the two lines \(t=0,\ z_1=\pm z_2\). At the origin the restricted gap is \((z_1^2-z_2^2)^2\) in the natural graph coordinates, and its optimal exponent is \(3/4\). At any nonzero point on either line, \(t\) is a regular coordinate on \(Q\), since the derivative of \(z_1^2-z_2^2\) there is nonzero. The gap is therefore a squared coordinate and has optimal exponent \(1/2\).
\end{example}

\begin{example}[A unique minimizer on a noncompact quadric]
On the hyperbolic paraboloid \(t=z^2-u^2\), let \(f_\rho=u^2+t^2+\rho t\) for \(0\le\rho\le1\). The restriction equals
\[
 \rho z^2+(1-\rho)u^2+(z^2-u^2)^2 .
\]
The origin is the unique global minimizer throughout this interval. The restricted Hessian is represented by \(2\diag(\rho,1-\rho)\), so the exponent is \(1/2\) for \(0<\rho<1\) and \(3/4\) at either endpoint.
\end{example}

\begin{example}[Why strict local minimality matters]
Consider \(f(z,u,t)=zt\) on the smooth quadric \(t=u^2\). Every \((z,0,0)\) with \(z>0\) is a local minimizer, and its restricted Hessian is singular. Such points are not globally optimal, since \(zu^2<0\) when \(z<0\) and \(u\ne0\). Locally at each of these minimizers, \(v=\sqrt z\,u\) is a valid coordinate and the gap is \(v^2\), with exponent \(1/2\).
\end{example}

\section{Conclusion}\label{sec:conclusion}

The local geometry at a global solution is determined by how the quadratic equality restricts to the kernel of the Lagrangian Hessian. A nonzero linear term on that kernel yields a squared-norm gap. When the linear term vanishes, a nonzero quadratic restriction yields an additional squared quadratic form and changes the optimal gradient exponent to \(3/4\). The same forms determine the sharp distance estimate to the solution set, including at intersections of solution branches. For a unique global minimizer the quartic term reduces to the fourth power of a norm, giving the dichotomy conjectured in \cite{BPT}. At an isolated feasible point the gradient inequality has no positive gaps to test, which accounts for the positive-dimensional assumption. A natural next question is which local normal forms and sharp gradient exponents arise when several quadratic equalities are imposed.

\section*{Statements and Declarations}

\paragraph{Funding.}
This work was supported by the National Natural Science Foundation of China (Grant No.~12631012).

\paragraph{Competing interests.}
The authors declare no competing interests.

\paragraph{Availability of data and materials.}
No datasets were used.

\paragraph{Statement.}
During the preparation of this manuscript, the authors used generative AI-assisted tools for language refinement, manuscript formatting, reference organization, and checking and refining proofs. The authors reviewed and revised all AI-assisted content and take full responsibility for the accuracy, analyses, and conclusions presented in this work.

\end{document}